\documentclass[12pt,reqno]{amsart}

\usepackage{multirow}
\usepackage{hhline}
\usepackage{float}
\usepackage{multirow}
\usepackage{mathtools}
\usepackage{times}
\usepackage[T1]{fontenc}
\usepackage{mathrsfs}
\usepackage{latexsym}
\usepackage[dvips]{graphics}
\usepackage[titletoc, title]{appendix}
\usepackage{amsmath,amsfonts,amsthm,amssymb,amscd}
\usepackage[dvipsnames]{xcolor}
\usepackage{hyperref}
\usepackage{amsmath}
\usepackage[utf8]{inputenc}

\usepackage{color}
\usepackage{breakurl}

\usepackage{comment}
\newcommand{\bburl}[1]{\textcolor{blue}{\url{#1}}}

\usepackage{caption}

\newtheorem{thm}{Theorem}[section]

\newtheorem{cor}[thm]{Corollary}

\newtheorem{lem}[thm]{Lemma}

\usepackage[utf8]{inputenc}

\DeclareFixedFont{\ttb}{T1}{txtt}{bx}{n}{12} 
\DeclareFixedFont{\ttm}{T1}{txtt}{m}{n}{12}  

\usepackage{color}
\definecolor{deepblue}{rgb}{0,0,0.5}
\definecolor{deepred}{rgb}{0.6,0,0}
\definecolor{deepgreen}{rgb}{0,0.5,0}

\usepackage{listings}

\newcommand\pythonstyle{\lstset{
language=Python,
basicstyle=\ttm,
morekeywords={self},              
keywordstyle=\ttb\color{deepblue},
emph={MyClass,__init__},          
emphstyle=\ttb\color{deepred},    
stringstyle=\color{deepgreen},
frame=tb,                         
showstringspaces=false
}}

\lstnewenvironment{python}[1][]
{
\pythonstyle
\lstset{#1}
}
{}

\newcommand\pythoninline[1]{{\pythonstyle\lstinline!#1!}}

\definecolor{ao}{rgb}{0.0, 0.5, 0.0}

\numberwithin{equation}{section}

\DeclareFontFamily{U}{mathx}{}
\DeclareFontShape{U}{mathx}{m}{n}{<-> mathx10}{}
\DeclareSymbolFont{mathx}{U}{mathx}{m}{n}
\DeclareMathAccent{\widehat}{0}{mathx}{"70}
\DeclareMathAccent{\widecheck}{0}{mathx}{"71}

\begin{document}

\title{When Powers in Cyclotomic Polynomials Are in Arithmetic Progression}

\author[H. V. Chu]{H\`ung Vi\d{\^e}t Chu}
\email{\textcolor{blue}{\href{mailto:hchu@wlu.edu}{hchu@wlu.edu}}}
\address{Department of Mathematics, Washington and Lee University, Lexington, VA 24450, USA}

\thanks{}



\maketitle

\begin{center}
\small{\textit{In memory of Florian Luca (1969--2026).}}
\end{center}

\begin{abstract}
Let $n$ be odd, squarefree, and composite. For a cyclotomic polynomial $\Phi_n(X) = \sum_{k=0}^{\phi(n)}c_{n,k} X^k$, let 
$$S_n^+\ :=\ \{k:c_{n,k} > 0\}\quad\mbox{and}\quad S_n^-\ :=\ \{k:c_{n,k} < 0\}.$$
In previous work, the author gave necessary conditions for $S_n^+$ or $S_n^-$ to be in arithmetic progression: $n$ must be even, and if $p < q$ are the two smallest prime factors of $n$, then $q\equiv \pm 1\mod p$. When 
$n$ is the product of two primes, these conditions are also sufficient. The main ingredient is a modulo argument that reveals the terms of $\Phi_n(X)$ at the two ends. The unsolved case in the previous work is when the number of prime factors of $n$ is even and at least $4$. Using the resultant between two cyclotomic polynomials, a method suggested by ChatGPT (GPT-6.2 Sol), we close the remaining case and thus, fully characterize all values of $n$ such that $S_n^+$ or $S_n^-$ is in arithmetic progression. Furthermore, we use the modulo argument to study the cases when $n$ is even and when $S_n^+\cup S_n^-$ is in arithmetic progression.
\end{abstract}


\section{Introduction} For $n\in\mathbb{N}$, the $n$\textsuperscript{th} cyclotomic polynomial is 
$$\Phi_n(X)\ :=\ \prod_{k=1, (k, n) = 1}^{n}\left(X-e^{2\pi k i/n}\right).$$
Each $\Phi_n(X)$ is a polynomial with integer coefficients and degree $\phi(n)$, where $\phi$ is the Euler totient function. The first few polynomials are 
$$\Phi_1(X) \ =\ X-1, \quad \Phi_2(X) \ =\ X+1,\quad \Phi_3(X)\ =\ X^2+X+1, \quad \Phi_4(X)\ =\ X^2+1.$$
It may be tempting to conjecture that all coefficients of $\Phi_n(X)$ are either $0$ or $\pm 1$. 
The conjecture is actually true when $n$ is the product of two distinct primes $p < q$ \cite{Migotti}, in which case, we have a relatively simple formula for $\Phi_{pq}(X)$ \cite{LL, Len}. However, the pattern breaks at the first $n$ that can be written as a product of three distinct odd primes: 
$$\Phi_{105}(X)\ =\ X^{48}+X^{47}+X^{46}-X^{43}-X^{42} - 2X^{41} - \cdots.$$
The readers may consult \cite{Ba, Bang, Bm, Be2, Be3, Leh, LMOES} for bounds for the coefficients, \cite{Be1, Dr} for the sign and parity of the middle coefficient, \cite{AAHL, CCLMS, HLLP, Zheng} for gaps and jumps between powers and coefficients, respectively, and \cite{Len, Sanna, Th} for surveys of various results. 

We recall several useful properties of cyclotomic polynomials. 

First, it suffices to focus on $\Phi_n(X)$ with odd, squarefree, and composite $n$ (\cite[Remark 2.2]{Th}). Henceforth, we use $n$ to denote an odd, squarefree, and composite natural number, and write $n = p_1p_2\cdots p_t$ for distinct odd primes $p_1 < p_2 < \cdots < p_t$. We also let $p$ and $q$, with $p < q$, denote odd primes. Finally, let $M$ be any positive integer. 

Second, the \textit{M\"{o}bius inversion formula for $\Phi_M(X)$}, with $M > 1$, is
\begin{equation}\label{e2}\Phi_M(X)\ =\ \prod_{d|M}(1-X^d)^{\mu(M/d)},\end{equation}
where $\mu$ is the M\"{o}bius function defined as
$$\mu(k)\ =\ \begin{cases}1, &\mbox{ if }k = 1;\\ 
(-1)^s, &\mbox{ if }k\mbox{ is the product of exactly }s\mbox{ distinct primes};\\
0,&\mbox{ otherwise}.\end{cases}$$
As an application of \eqref{e2}, we have
\begin{equation}\label{e4}\Phi_p(X)\ =\ (1-X)^{\mu(p)}(1-X^p)^{\mu(1)}\ =\ \frac{1-X^p}{1-X}\ =\ 1+X+\cdots+X^{p-1}.\end{equation}

Third, given an integer $j$ having at least two distinct prime factors and an odd prime $p$ that does not divide $j$, we have
\begin{equation}\label{e1}
    \prod_{k = 1}^{p-1} \Phi_{pj}\left(e^{k2\pi i/p}\right)\ =\ 1.
\end{equation}
The left side of \eqref{e1} is the resultant between $\Phi_{pj}(X)$ and $\Phi_p(X)$ (see \cite[(2.4)]{Apostol}), and the identity follows from \cite[Theorem 4]{Apostol}. For related work on resultants of cyclotomic polynomials, see \cite{Apostol, BHM, Diederichsen, Dr2, Louboutin}. To make the paper self-contained, we give a short proof of \eqref{e1} later.

Last but not least, for every $M>1$, the terms in $\Phi_M(X)$ are symmetric, $\Phi_M(1) = 1$ if $M$ has at least $2$ distinct prime factors, and 
\begin{equation}\label{e3}\Phi_{2M}(X)\ =\ \Phi_M(-X),\end{equation}
whenever $M$ is odd. 

The present paper continues the work of the author \cite{Chu}. For each $M$, let $c_{M,k}$ be the coefficient of $X^k$ in $\Phi_M(X)$. We define
$$S_M^+\ :=\ \{k\,:\, c_{M,k} > 0\}\quad\mbox{and}\quad S_M^- \ :=\ \{k\,:\, c_{M,k} < 0\}.$$
Then  \cite[Theorems 1 and 2]{Chu} give necessary conditions for when $S_n^+$ and $S_n^-$ are in \textit{arithmetic progression} (AP). Here an arithmetic progression is a list of numbers where each term is found by adding the same constant to the previous term. By convention, a singleton is an arithmetic progression. In particular, if $n$ has an odd number of prime factors, i.e., $t$ is odd, then neither $S_n^+$ nor $S_n^-$ are in AP. If $t$ is even and $S_n^+$ is in AP, then $p_2 \equiv 1\mod p_1$; if instead,  $S_n^-$ is in AP, then $p_2\equiv -1\mod p_1$. When $t = 2$, these necessary conditions are also sufficient (\cite[Corollary 2]{Chu}). Thus, the remaining case is when $t$ is an even number at least $4$ as \cite{Chu} could not tell whether $S_n^+$ or $S_n^-$ can be in AP. Our first result fills in this gap.

Interestingly, the congruence condition $q\equiv \pm 1\mod p$ also appeared in earlier work coauthored by Luca \cite[Theorem 3.2]{CCLMS}. 

\begin{thm}\label{m1}
    If $n = p_1p_2\cdots p_t$ with $t\ge 4$ and $2|t$, then neither $S_n^-$ nor $S_n^+$ are in AP.
\end{thm}

\begin{cor} Let $n$ be an odd, squarefree, and composite natural number. 
\begin{enumerate}
    \item The set $S_n^+$ is in AP if and only if $n = pq$ for two odd primes $p < q$ and $q \equiv 1\mod p$. 
    \item The set $S_n^-$ is in AP if and only if $n = pq$ for two odd primes $p < q$ and $q\equiv -1\mod p$.
\end{enumerate}
\end{cor}

\begin{proof}
    If $n = pq$ with two odd primes $p < q$ and $q\equiv 1\mod p$, then \cite[Corollary 2]{Chu} guarantees that
    $S_n^+$ is in AP. Conversely, if $S_n^+$ is in AP, then $t$ cannot be odd due to \cite[Theorem 1]{Chu}, and $t$ cannot be even and greater than $2$ by Theorem \ref{m1}. It follows that $t$ must be $2$, and $n = pq$. By \cite[Corollary 2]{Chu}, we must have $q\equiv 1\mod p$. The proof for $S_n^-$ is similar. 
\end{proof}

There are two main ingredients in the proof of Theorem \ref{m1}. The first ingredient is \eqref{e2} modulo $X^{p+2}$, where $p$ is the smallest prime factor of $n$, that gives the initial terms of $\Phi_n(X)$. This is the technique used in Lehmer's presentation of Schur's proof \cite{Leh}, which shows that there exist cyclotomic polynomials with coefficients arbitrarily large in absolute value. The author also used this modulo argument in \cite{Chu}. The second ingredient, which is recommended by ChatGPT (GPT-6.2 Sol) \cite{GPT} and is the driving force behind the solution, is the resultant identity \eqref{e1}. By assuming that $S_n^+$ or $S_n^-$ is in AP, we use the initial terms known from the first ingredient to obtain these sets in full and witness the failure of \eqref{e1}, which is a contradiction.

The situation changes slightly when we replace $n$ by an even, squarefree, and composite $N$. It turns out that $\Phi_{30}(X)$ is the wildcard. 
\begin{thm}\label{m2}
Let $N$ be an even, squarefree, and composite natural number. 
\begin{enumerate}
    \item The set $S^+_N$ is in AP if and only if $N = 2p$ for some odd prime $p$.
    \item The set $S^-_N$ is in AP if and only if $N = 2p$ for some odd prime $p$, or $N = 30$. 
\end{enumerate}
\end{thm}

Finally, we end with a result that applies to all natural numbers $M$ whose $T_M :=S_M^+\cup S_M^-$ are in AP.
\begin{thm}\label{m3}
    For every natural number $M$, the set $T_M$ is in AP if and only if $M$ has at most one distinct odd prime factor. 
\end{thm}

\section{Preliminary results}

We use \eqref{e2} to obtain some modulo identities to be used in due course. 

\begin{lem}\label{lem:modulo}
    If $t$ is even, then 
    $$\Phi_n(X)\ \equiv\ 1-X+X^{p_1}-X^{p_1+1}\mod X^{p_1+2},$$
    which implies that the tail of $\Phi_n(X)$ is 
    $$1 - X + X^{p_1} - X^{p_1+1}.$$
    Consequently, $S_n^+$ is in AP if and only if 
    $$S_n^+\ =\ \{0, p_1, 2p_1, \ldots, \phi(n)-p_1, \phi(n)\}.$$ Likewise,
    $S_n^-$ is in AP if and only if 
    $$S_n^- \ =\ \{1, 1+p_1, 1+2p_1, \ldots, \phi(n)-1-p_1,\phi(n)-1\}.$$
\end{lem}

\begin{proof}
    By \eqref{e2} and taking modulo $X^{p_1+2}$, we have
    \begin{align*}
        \Phi_n(X)&\ =\ \prod_{d|n} (1-X^d)^{\mu(n/d)}\\
        &\ \equiv\ (1-X)^{\mu(n)}(1-X^{p_1})^{\mu(n/p_1)}\\
        &\ =\ (1-X)(1-X^{p_1})^{-1}\\
        &\ =\ (1-X)(1+X^{p_1} + X^{2p_1} + X^{3p_1} + \cdots)\\
        &\ \equiv\ (1-X)(1+X^{p_1})\\
        &\ =\ 1-X+X^{p_1}-X^{p_1+1}.
    \end{align*}
    Furthermore, $1-X +X^{p_1}-X^{p_1+1}$ is the tail because
    $$\deg \Phi_n(X)\ =\ \phi(n)\ \ge\ (p_1-1)(p_2-1)\ \ge\ (p_1-1)(5-1)\ >\  p_1+2.$$
    This proves the first statement. The second and the third statements follow immediately from the first one and that $\Phi_n(X)$ is symmetric. 
\end{proof}

\begin{lem}\label{lem:modulo2}
If $t$ is odd, then
$$\Phi_n(X)\ \equiv\ 1 + X + X^2 + \cdots + X^{p_1-1}\mod X^{p_2}.$$
Consequently,
$$\Phi_n(X)\ =\ 1 + X + X^2 + \cdots + X^{p_1-1} + \cdots,$$
and 
$$c_{n, p_1}\ =\ c_{n, p_1 + 1} \ =\ \cdots\ =\ c_{n, p_2-1}\ =\ 0.$$
\end{lem}

\begin{proof}
    By \eqref{e2} and taking modulo $X^{p_2}$, we have
    \begin{align*}
        \Phi_n(X) &\ =\ \prod_{d|n} (1-X^d)^{\mu(n/d)}\\
        &\ \equiv\ (1-X)^{-1}(1-X^{p_1})^{\mu(n/p_1)}\\
        &\ =\ \frac{1-X^{p_1}}{1-X}\\
        &\ =\ 1 + X + X^2 + \cdots + X^{p_1-1}.
    \end{align*}
The second statement follows from the fact that
$$\deg \Phi_n(X)\ =\ \phi(n)\ \ge\ (p_1-1)(p_2-1)(p_3-1)\ \ge\ p_2.$$
\end{proof}
We end this section with a short proof of \eqref{e1}.
\begin{proof}[Proof of \eqref{e1}]
    Since $p\nmid j$, \cite[Lemma 1.1]{Sanna} gives
    $$\Phi_{pj}(X)\ =\ \frac{\Phi_j(X^p)}{\Phi_j(X)}.$$
    Note that $e^{k2\pi i /p}$ is not a root of $\Phi_j$ because  $e^{k2\pi i /p}$ has order $p$, while roots of $\Phi_j$ has order $j$. 
    Replacing $X$ by $e^{k2\pi i /p}$ for every $k\in \{1, 2, \ldots, p-1\}$, we obtain
    $$\Phi_{pj}(e^{k2\pi i /p})\ =\ \frac{\Phi_j(e^{k2\pi i})}{\Phi_{j}(e^{k2\pi i /p})}\ =\ \frac{1}{\Phi_{j}(e^{k2\pi i /p})},$$
    where the last equality is due to the fact that $j$ has at least two prime factors. 
    Hence, it suffices to verify that
    $$\prod_{k=1}^{p-1}\Phi_{j}(e^{k2\pi i /p})\ =\ 1.$$
    The M\"{o}bius inversion formula \eqref{e2} gives
    \begin{equation}\label{e5}\prod_{k=1}^{p-1}\Phi_{j}(e^{k2\pi i /p})\ =\ \prod_{k=1}^{p-1}\prod_{d|j}(1 - e^{dk2\pi i /p})^{\mu(j/d)}\ =\ \prod_{d|j} \left(\prod_{k=1}^{p-1}(1 - e^{dk2\pi i /p})\right)^{\mu(j/d)}.\end{equation}
    Since $p\nmid j$, for every divisor $d$ of $j$, we have 
    $$\{d, 2d, \ldots, (p-1)d\}\ =\ \{1, 2, \ldots, p-1\}\mod p.$$
    Hence, we deduce from \eqref{e5} and $\sum_{d|j}\mu(j/d) = 0$ that
    \begin{align*}
    \prod_{k=1}^{p-1}\Phi_{j}(e^{k2\pi i /p})&\ =\ \prod_{d|j} \left(\prod_{k=1}^{p-1}(1 - e^{k2\pi i /p})\right)^{\mu(j/d)}\\
    &\ =\ \left(\prod_{k=1}^{p-1}(1 - e^{k2\pi i /p})\right)^{\sum_{d|j}\mu(j/d)}\ =\ 1.
    \end{align*}
\end{proof}

\section{Proof of Theorem \ref{m1}}
We divide the proof of Theorem \ref{m1} into two parts, dealing with $S_n^+$ and $S_n^-$, separately. We let 
$$\zeta \ :=\ e^{2\pi i/p_1}, \quad A\ :=\ \sum_{\ell\in S_n^+}c_{n,\ell}, \quad\mbox{and}\quad B\ :=\ -\sum_{\ell\in S_n^-}c_{n,\ell}.$$
Then $A - B = 1$ because $\Phi_n(1) = 1$.

\begin{proof}[Proof of Theorem \ref{m1} for $S_n^+$]
We prove by contradiction. Suppose that $S_n^+$ is in AP. By Lemma \ref{lem:modulo}, we have $S_n^+ = \{0, p_1, 2p_1, \ldots, \phi(n)-p_1, \phi(n)\}$, so every element of $S_n^+$ is a multiple of $p_1$. As a result, $\zeta^\ell = 1$ for every $\ell\in S_n^+$. Pick $k\in \{1, 2, \ldots, p_1-1\}$. We have
\begin{align*}
    \Phi_{n}(\zeta^k) &\ =\ \sum_{\ell\in S_n^+}c_{n, \ell} (\zeta^k)^\ell + \sum_{\ell\in S_n^-}c_{n,\ell} (\zeta^k)^\ell\\
    &\ =\ \sum_{\ell\in S_n^+} c_{n,\ell} + \sum_{\ell\in S_n^-}c_{n,\ell} (\zeta^k)^\ell\\
    &\ =\ A + \sum_{\ell\in S_n^-}c_{n,\ell} (\zeta^k)^\ell\\
    &\ =\ (A - B) + \sum_{\ell\in S_n^-}c_{n,\ell} ((\zeta^k)^\ell-1).
\end{align*}
Hence,
$$\operatorname{Re} \Phi_{n}(\zeta^k)\ =\ 1 + \sum_{\ell\in S_n^-}\underbrace{c_{n,\ell}}_{<0} \underbrace{(\operatorname{Re}(\zeta^{k\ell})-1)}_{\le 0}\ >\ 1,$$
where the last inequality is due to $1\in S_n^-$ and $\operatorname{Re}(\zeta^k)<1$. Therefore,
$$\prod_{k=1}^{p_1-1}|\Phi_{n}(\zeta^k)|\ >\ 1,$$
which contradicts \eqref{e1}.
\end{proof}

The proof for $S_n^-$ shares the same spirit but involves more intricate estimates.

\begin{proof}[Proof of Theorem \ref{m1} for $S_n^-$]
    Suppose, for a contradiction, that $S_n^-$ is in AP. By Lemma \ref{lem:modulo}, $S_n^- = \{1, 1+ p_1, 1+2p_1, \ldots, \phi(n)-1-p_1, \phi(n)-1\}$, so every element of $S_n^-$ is $1\mod p_1$. This motivates us to consider  $\zeta^{-k}\Phi_n(\zeta^k)$ for $k\in \{1, 2, \ldots, p_1-1\}$. Our goal is to show $\operatorname{Re}(\zeta^{-k}\Phi_n(\zeta^k)) < -1$. We have
    \begin{align*}
        \zeta^{-k}\Phi_n(\zeta^k)&\ =\ \sum_{\ell\in S_n^+}c_{n, \ell} (\zeta^k)^{\ell-1} + \sum_{\ell\in S_n^-}c_{n,\ell} (\zeta^k)^{\ell-1} \\
        &\ =\ \sum_{\ell\in S_n^+}c_{n, \ell} \zeta^{k(\ell-1)} + \sum_{\ell\in S_n^-}c_{n,\ell}\qquad (\mbox{because } \ell\equiv 1\mod p_1)\\
        &\ =\  \sum_{\ell\in S_n^+}c_{n, \ell} \zeta^{k(\ell-1)} - B.
    \end{align*}
    Since $p_1\nmid k(\ell-1)$ for every $\ell\in S_n^+$ as all powers congruent to $1\mod p$ are in $S_n^-$, 
    $$\operatorname{Re}(\zeta^{k(\ell-1)})\ \le\  \operatorname{Re}(\zeta) \ =\ \cos \left(\frac{2\pi}{p_1}\right).$$
    Therefore, 
    \begin{align}\label{e6}
    \operatorname{Re} \zeta^{-k}\Phi_n(\zeta^k)&\ \le\  \cos \left(\frac{2\pi}{p_1}\right)A - B\nonumber\\
    &\ =\ \cos \left(\frac{2\pi}{p_1}\right)(B+1) - B\nonumber\\
    &\ =\ \cos \left(\frac{2\pi}{p_1}\right) - B\left(1-\cos \left(\frac{2\pi}{p_1}\right)\right).
    \end{align}

    We now find a lower bound for $B$. Since each negative coefficient is at most $-1$, and $p_1-1\ge 2$, 
    \begin{align}\label{e7}
    B \ \ge\ |S_n^-|\ =\ \frac{\phi(n)-2}{p_1}+1&\ >\ \frac{(p_1-1)(p_2-1)(p_3-1)(p_4-1)}{p_1}\nonumber\\
    &\ \ge\ \frac{2p_1^3}{p_1} \ =\  2p_1^2.
    \end{align}

    Combining \eqref{e6} and \eqref{e7}, we obtain
    \begin{equation}\label{e8}\operatorname{Re} \zeta^{-k}\Phi_n(\zeta^k)\ <\ \cos \left(\frac{2\pi}{p_1}\right) - 2p_1^2\left(1-\cos \left(\frac{2\pi}{p_1}\right)\right).\end{equation}
    Since $0 < \pi/p_1 \le \pi/3$, 
    $$\frac{1+\cos \left(\frac{2\pi}{p_1}\right)}{1-\cos\left(\frac{2\pi}{p_1}\right)}\ =\ \cot^2\left(\frac{\pi}{p_1}\right)\ <\ \frac{p_1^2}{\pi^2}.$$
    It follows from \eqref{e8} that
    \begin{align*}
    \operatorname{Re} \zeta^{-k}\Phi_n(\zeta^k) &\ <\ \cos \left(\frac{2\pi}{p_1}\right)-2\pi^2\left(1+\cos \left(\frac{2\pi}{p_1}\right)\right)\\
    &\ =\ (1-2\pi^2)\cos \left(\frac{2\pi}{p_1}\right) - 2\pi^2 \ <\ -1.
    \end{align*}
    This implies 
    $$|\Phi_n(\zeta^k)| \ =\ |\zeta^{-k}\Phi_n(\zeta^k)| \ >\ 1,$$
    which contradicts \eqref{e1}.
\end{proof}

\section{More applications of the modulo argument}

We show more applications of the modulo argument by using Lemmas \ref{lem:modulo} and \ref{lem:modulo2} to prove Theorems \ref{m2} and \ref{m3}.

First, if $N = 2p$ for some odd prime $p$, then by \eqref{e3} and \eqref{e4},
$$\Phi_N(X)\ =\ \Phi_p(-X)\ =\ 1 - X + X^2 - X^3 + \cdots + X^{p-1},$$
so 
$$S_N^+\ =\ \{0, 2, \ldots, p-1\}\quad\mbox{and}\quad S_N^-\ =\ \{1, 3, \ldots, p-2\}.$$
Both of the sets are in AP. We also have 
$$\Phi_{30}(X)\ =\ X^8+X^7-X^5-X^4-X^3+X+1,$$
so $S_{30}^- = \{3, 4, 5\}$, which is in AP.
These confirm the backward implications in Theorem \ref{m2}. We prove the forward implications. 

\begin{proof}[Forward implication in Theorem \ref{m2} for $S_N^+$] Assume that $S_N^+$ is in AP. Suppose, for a contradiction, that $N$ has an even number of odd prime factors, with $p$ being its smallest odd prime factor. By Lemma \ref{lem:modulo}, we have
$$\Phi_N(X)\ =\ \Phi_{N/2}(-X)\ \equiv\ 1+X-X^{p}-X^{p+1}\mod X^{p+2}.$$
Hence, $0, 1\in S_N^+$, so $S_N^+ = \{0,1, \ldots, \phi(N)-1,\phi(N)\}$, which contradicts that $c_{N, p} = -1$.
Therefore, $N$ must have an odd number of odd prime factors. Write $N = 2q_1 q_2 \cdots q_s$, with an odd $s$ and $q_1 < q_2 < \cdots < q_s$ are distinct odd primes. 

Suppose, for a contradiction, that $s\ge 3$. By Lemma \ref{lem:modulo2}, we have
\begin{equation}\label{e9}\Phi_N(X)\ =\ \Phi_{N/2}(-X)\ \equiv\ 1 - X + X^2 - X^3 + \cdots -X^{q_1 - 2} + X^{q_1-1}\mod X^{q_2}.\end{equation}
Then $0, 2\in S_N^+$, so $S_N^+ = \{0, 2, 4, \ldots, \phi(N)-2,\phi(N)\}$. However, by \eqref{e9}, $q_1+1$ is not in $S_N^+$. This is a contradiction.

Therefore, $s = 1$, and $N = 2p$ for some odd prime $p$. 
\end{proof}

\begin{proof}[Forward implication in Theorem \ref{m2} for $S_N^-$] Assume that $S_N^-$ is in AP. Suppose  that $N$ has an even number of odd prime factors, with $p$ being its smallest odd prime factor. By Lemma \ref{lem:modulo}, we have
$$\Phi_N(X)\ =\ \Phi_{N/2}(-X)\ \equiv\ 1+X-X^{p}-X^{p+1}\mod X^{p+2}.$$
Hence, $p, p+1\in S_N^-$, so 
\begin{equation}\label{e10}S_N^- \ =\ \{p, p+1, \ldots, \phi(N)-p-1,\phi(N)-p\},\end{equation} and $S_N^+ = \{0, 1, \phi(N)-1, \phi(N)\}$. Due to symmetry of $\Phi_N$, we must have
$$c_{N, \phi(N)} \ =\  c_{N, 0} \ =\ 1\quad\mbox{and}\quad c_{N, \phi(N)-1}\ =\ c_{N, 1}\ = \ 1.$$
Hence, $\sum_{k\in S_N^+}c_{N,k} = 4$. Meanwhile, since $N$ is composite, we have $\Phi_N(1) = 1 = \sum_{k\in S_N^+}c_{N,k} + \sum_{k\in S_N^-}c_{N,k}$. Therefore, 
$$\sum_{k\in S_N^-}c_{N,k}\ =\ -3.$$
Since $c_{N, p} = c_{N, p+1} = -1$, we must have $c_{N, p+2} = -1$, and 
\begin{equation}\label{e11}S_N^-\ =\ \{p, p+1, p+2\}.\end{equation}
We deduce from \eqref{e10} and \eqref{e11} that 
$$\phi(N) - p\ =\ p+2, \quad\mbox{so}\quad \phi(N) \ =\ 2p+2.$$
If $q_1, \ldots, q_s$ are the other odd prime factors of $N$, then 
$$2p + 2\ =\ \phi(N)\ \ge\ (p-1)(q_1-1)\cdots(q_s -1).$$
Hence,
$$(q_1-1)\cdots (q_s-1)\ \le\ \frac{2p+2}{p-1}\ =\ 2 + \frac{4}{p-1}.$$
This inequality implies that $s=1$, $p = 3$, and $q_1 = 5$. Therefore, $N = 2pq_1 = 30$. 

Next, suppose, for a contradiction, that $N = 2q_1 q_2 \cdots q_s$, with an odd $s\ge 3$ and $q_1 < q_2 < \cdots < q_s$ are distinct odd primes. If $q_1\ge 5$, then \eqref{e9} gives
$$S_N^- \ =\ \{1, 3,\ldots, \phi(N)-1\},$$
namely the set of all odd integers between $1$ and $\phi(N)$. However, \eqref{e9} also implies that $q_1$ is not in $S_N^-$. Hence, the rest of the proof considers $q_1 = 3$. Unfortunately, \eqref{e9} is no longer useful as it only gives $1\in S_N^-$. We need a larger modulo than $X^{q_2}$ to obtain more information about the coefficients. We consider $X^{2q_2+2}$. By the M\"{o}bius inversion formula and taking modulo $X^{2q_2 + 2}$, we obtain
\begin{align}\label{e13}
    \Phi_N(X)&\ =\ \Phi_{N/2}(-X)\nonumber\\
    &\ =\ \prod_{d|(N/2)}(1-(-X)^{d})^{\mu\left(\frac{N}{2d}\right)}\nonumber\\
    &\ \equiv\ \frac{1}{1+X}\prod_{\substack{d|(N/2)\\ d\mbox{ \footnotesize{prime}}\\ d\le 2q_2+1}}(1-(-X)^{d})^{\mu\left(\frac{N}{2d}\right)} \qquad\mbox{(any composite $d$ is at least $2q_2+2$)}\nonumber\\
    &\ =\ \frac{1+X^3}{1+X}\prod_{3 < q_i\le 2q_2+1}(1+X^{q_i})\nonumber\\
    &\ =\ (1-X+X^2)\prod_{q_2 \le q_i\le 2q_2+1}(1+X^{q_i})\nonumber\\
    &\ \equiv\  (1-X+X^2)\left(1+\sum_{q_2\le q_i\le 2q_2+1} X^{q_i}\right)
\end{align}
because the sum of any two primes $q_i\ge q_2$ is at least $2q_2+2$. Hence, the two smallest elements of $S_N^-$ are $1$ and $q_2+1$, so the common difference is $q_2$. Furthermore,
$$\phi(N)\ \ge\ (q_1-1)(q_2-1)(q_3-1)\ \ge\ 2(q_2-1)(q_2+1)\ > \ 2q_2+2.$$
Therefore, $2q_2+1$ must be in $S_N^-$. By \eqref{e13}, there must exist a prime $q_i$ with $q_i+1 = 2q_2 + 1$, which means $q_i = 2q_2$. However, this contradicts the primality of $q_i$. 

We conclude that either $N = 2p$ for some odd prime $p$, or $N = 30$. 
\end{proof}

Since Theorem \ref{m3} applies to all positive integers $M$, our first task is to reduce $M$ to the case of an odd and squarefree integer. Then the standard modulo argument finishes the proof. 

\begin{proof}[Proof of Theorem \ref{m3}]
    Let $M = hu$, where $h$ is the product of all distinct prime factors of $M$. Observe that for each divisor $d$ of $M$,  the integer $M/d$ is squarefree if and only if $u$ divides $d$. Indeed, if $u$ divides $d$, write $d = uj$, and $M/d = M/(uj) = h/j$, which is squarefree. Conversely, if $M/d$ is squarefree, then $M/d$ divides $h$. Write $h = Mj/d$. Then $hd = huj$, so $d = uj$. Hence, $u$ divides $d$.

    If $M = 1$, then $\Phi_1(X) = X-1$, and $T_M = \{0,1\}$, so the theorem holds. Assume that $M > 1$. By the M\"{o}bius inversion formula, we need to consider only $d$ with $M/d$ being squarefree, so
    \begin{align*}
        \Phi_M(X)&\ =\ \prod_{d|M} (1-X^d)^{\mu(M/d)}\\
        &\ =\ \prod_{uj|hu} (1-X^{uj})^{\mu(hu/(uj))}\\
        &\ =\ \prod_{j|h} (1-(X^{u})^j)^{\mu(h/j)}\ =\ \Phi_h(X^u).
    \end{align*}
    Hence, $T_M$ is in AP if and only if $T_h$ is in AP. Furthermore, define 
    $$m \ =\ \begin{cases}h, &\mbox{ if }h\mbox{ is odd};\\ h/2, &\mbox{ if }h\mbox{ is even}.\end{cases}$$
    Suppose that $m > 1$. If $h$ is even, then $\Phi_h(X) = \Phi_m(-X)$; if $h$ is odd, then $\Phi_h(X) = \Phi_m(X)$. In both cases, $T_h = T_m$. The equality also holds when $m = 1$. 

    We have reduced the problem to when $T_m$ is in AP, where $m$ is odd and squarefree. 

    \medskip
    Case 1: $m = 1$. We have $\Phi_1(X) = X-1$, so $T_1 = \{0,1\}$, which is in AP.

    \medskip
    Case 2: $m$ is a prime. By \eqref{e4}, $T_m = \{0, 1, \ldots, m-1\}$, which is in AP.

    \medskip
    Case 3: $m$ is composite. Write $m = q_1q_2\cdots q_s$, with $s\ge 2$ and $q_1 < q_2 < \cdots < q_s$ are  odd primes.
    
    If $s$ is even, by Lemma \ref{lem:modulo}, the smallest elements in $T_m$ are $0, 1, q_1, q_1+1$, which implies that $T_m$ is not in AP.

    If $s$ is odd, by Lemma \ref{lem:modulo2}, we have $T_m = \{0, 1, \ldots, \phi(m)\}$; however, Lemma \ref{lem:modulo2} guarantees that $q_1\notin T_m$, and $0<q_1<\phi(m)$.

The above analysis shows that $T_M$ is in AP if and only if $M$ has at most one distinct odd prime factor. 
\end{proof}

\section*{Declaration of generative AI use}
The author conceived the research project, formulated the research questions, and designed the structure of the paper. OpenAI's ChatGPT (GPT-6.2 Sol) \cite{GPT} was used to develop mathematical arguments and prepare an initial draft. The narrative and all the wording in the final manuscript are those of the author and are not AI-generated. The author critically analyzed, verified, revised, and simplified the AI-generated proofs. For example, the author substantially shortened the proof of Theorem \ref{m2} by replacing several arguments with direct coefficient comparisons. The author takes full responsibility for the contents of the paper.


\ \\
\end{document}